\documentclass[12pt]{article}

\usepackage{CJK,CJKnumb,amsmath}
\usepackage{amsfonts}
\usepackage{amsthm}
\usepackage{geometry}
\usepackage{mathrsfs}
\usepackage{amsmath}
\usepackage{amssymb}
\usepackage{amsfonts}
\usepackage[percent]{overpic}
\usepackage{bm}
\usepackage[all]{xy}
\usepackage{graphicx}
\usepackage{subfigure}
\usepackage{latexsym}
\usepackage[colorlinks, linkcolor=blue, anchorcolor=blue, citecolor=blue]{hyperref}
\usepackage{epigraph}
\usepackage{hyperref}
\usepackage{fancyhdr}
\usepackage{comment}

\usepackage{mathtools}
\mathtoolsset{showonlyrefs}

\numberwithin{equation}{section}
\usepackage{orcidlink}
\newtheorem*{ack}{Acknowledgment}

\newtheorem{theorem}{Theorem}[section]
\newtheorem{lemma}{Lemma}[section]
\theoremstyle{definition}
\newtheorem{example}{Example}[section]
\newcommand{\C}{\mathbb C}
\newcommand{\R}{\mathbb R}
\newcommand{\B}{\mathcal B}
\newcommand{\E}{\mathcal E}
\newcommand{\dimH}{\dim_{\mathrm H}}
\newcommand{\dimP}{\dim_{\mathrm P}}
\DeclareMathOperator{\area}{area}
\DeclareMathOperator{\meas}{meas}
\DeclareMathOperator{\dens}{dens}
\DeclareMathOperator{\diam}{diam}
\DeclareMathOperator{\dist}{dist}
\DeclareMathOperator{\re}{Re}
\DeclareMathOperator{\im}{Im}
\newcommand{\dd}{\,d}
\newcommand{\Dbar}{\overline{D}}
\begin{document}

\title{Hausdorff dimension of escaping sets of entire functions bounded on a curve tending to infinity}
\author{Weiwei Cui\orcidlink{0000-0003-2505-4710}\thanks{The author was partially supported by NSFC (No.\ 12401105, No.\ 12522108) and Shandong Provincial NSF for Excellent Young Scientists Program (Overseas) (No.\ 2025HWYQ-021).}}
\date{}
\maketitle

\begin{abstract}
We prove that the Hausdorff dimension of the escaping set of a finite order entire function bounded on a curve tending to infinity is two. This generalizes a well-known result of Bara\'nski and Schubert and also strengthens a result of Bergweiler on packing dimension in the case of finite order.
\end{abstract}

\section{Introduction and main results}

Let $f$ be a transcendental entire function. The Julia set $J(f)$ of $f$ consists of all points at which the iterates of $f$ do not form a normal family. Its complement is the Fatou set of $f$, denoted by $F(f)$. The escaping set of $f$ is defined as
\[
 I(f)=\{z\in\C:f^n(z)\to\infty\text{ as }n\to\infty\}.
\]
These sets are the main studying objects in the iteration theory of transcendental entire functions and have been studied from various aspects. We refer to \cite{bergweiler1} for an introduction to transcendental dynamics and to \cite{bergweiler25} for a detailed account of the escaping set.

The order of an entire function $f$ is defined as
\[\rho(f):=\limsup_{r\to\infty}\frac{\log\log M(r,f)}{\log r}.\]
Here $M(r,f)$ is the maximum modulus. $f$ is said to be of \emph{finite order} if $\rho(f)<\infty$.

We are interested in studying fractal dimensions of the Julia and escaping sets. In 1980s, Eremenko \cite{eremenko3} proved that for any entire function $f$, one has $I(f)\neq\emptyset$, $J(f)=\partial I(f)$ and $J(f)\cap I(f)\neq\emptyset$. McMullen \cite{mcmullen11} proved first that the escaping set of exponential maps $\lambda e^z$ has Hausdorff dimension $2$ and in this case the escaping set is a subset of the Julia set.  \cite{mcmullen11} is the starting point of many subsequent research, aiming for estimating various fractal dimensions of the Julia and escaping sets. See, for instance, \cite{kotus7,stallard3} for a survey on relative results. For a set $A\subset\C$, let $\dimP A$ and $\dimH A$ denote the packing and Hausdorff dimensions of $A$, respectively.

Recall that the class $\B$ consists of transcendental entire functions with a bounded set of critical and asymptotic values. Note that $f\in\B$, then $f$ is bounded on a curve tending to infinity and satisfies $I(f)\subset J(f)$ \cite{eremenko2}. For $f\in\B$, Rippon and Stallard \cite{rippon7} showed that $\dimP J(f)=2$. If, in addition, $f$ has finite order, Bara\'nski \cite{baranski1} and Schubert \cite{schubert} proved independently that $\dimH J(f)=2$.

The result of Rippon and Stallard mentioned above was generalized by Bergweiler to the setting of entire functions bounded on a curve tending to infinity \cite[Corollary~1.1]{bergweiler26}.

\begin{theorem}[Bergweiler]\label{bergweiler}
Let $f$ be a transcendental entire function bounded on a curve tending
to infinity. Then
\[
 \dimP(I(f)\cap J(f))=2.
\]
In particular, $\dimP I(f)=2$.
\end{theorem}

We generalize the result of Bara\'nski and Schubert to the setting considered by Bergweiler and prove the following result.

\begin{theorem}\label{maintheorem}
Let $f$ be a transcendental entire function bounded on a curve tending to infinity. If, in addition, $f$ has finite order, then
\[\dimH(I(f)\cap J(f))=2.\]
In particular, $\dimH I(f)=2$.
\end{theorem}

Thus for functions of finite order we may replace packing dimension in Theorem~\ref{bergweiler} by Hausdorff dimension. We remark, however, that the assumption on the order in Theorem~\ref{maintheorem} cannot be omitted. In fact, Rempe and Stallard \cite[Theorem~1.5]{rempe11} constructed, for each $d\in[1,2)$, an entire function $f\in\B$ of infinite order such that $\dimH I(f)=d$.

\begin{comment}
As was pointed out in \cite[Theorem~9.6 and the paragraph following
it]{bergweiler25}, their proofs actually give $\dimH I(f)=2$.
For further results on the dynamics of functions in $\B$ we refer
to \cite{sixsmith6} and the references therein.
\end{comment}

A simple example of a function satisfying the assumptions of Theorem~\ref{maintheorem} but not in the class $\B$ is
\[
 f(z)=\frac{\sin z}{e^z}.
\]
$f$ has order one and tends to zero along the positive real axis. On the other hand, $x_k=\pi/4-k\pi$, $k\in\mathbb N$, are critical points of $f$ and $|f(x_k)|=e^{-x_k}/\sqrt{2}\to\infty$.

We note that a non-constant entire function bounded on a curve
tending to infinity has lower order at least $1/2$ by the $\cos\pi\rho$ theorem
\cite[Chapter~5, Theorem~3.4]{goldbergmero}. On the other hand, by
the Denjoy--Carleman--Ahlfors theorem, an entire function of finite
order can have only finitely many finite asymptotic values.

Bergweiler, Karpi\'nska and Stallard \cite[Theorem~1.2]{bergweiler10} generalized the result of Bara\'nski and Schubert to functions in $\B$ of ``small'' infinite order. It is conceivable that Theorem~\ref{maintheorem} also allows for such an extension. We also remark that the conclusion of Theorem \ref{bergweiler} holds under a general growth condition \cite{bergweiler26}. This should also be true for our result. We leave all these to interested readers, but keep the present condition to make the strategy of proof more coherent.

\medskip

\noindent{\textbf{Idea of proof.}} This work builds on the work of Bergweiler \cite{bergweiler26} on packing dimension of escaping sets (see also Bergweiler and Karpi\'nska \cite{bergweiler8} for the Hausdorff dimension aspect). We shall need an estimate of the logarithmic derivative of $f$ in certain annuli. For this purpose we consider radii $r$ for which $T(4r,f)\leq D_0T(r,f)$, where $T(r,f)$ is the Nevanlinna characteristic and $D_0$ is a suitable constant. The key point is to find sufficiently many disks in $r<|z|<2r$ such that, for the center $b$ of each disk, the same inequality holds with $r$ replaced by $|f(b)|$. This allows us to repeat the construction and apply McMullen's result to give a lower bound for the Hausdorff dimension.

\medskip

\noindent{\textbf{Subsequent research.}} The paper (and also that of Bergweiler \cite{bergweiler26}) develops a framework with which one can estimate dimensions of the Julia and escaping sets. In a forthcoming paper with Xingyu Li, this will be refined significantly to give results concerning escaping and fast escaping sets. The present paper could be regarded as a warm-up.

\begin{ack}
We would like to thank Walter Bergweiler for pointing out a mistake in an early version of the paper and also for making us aware of the paper \cite{bergweiler26}.
\end{ack}

\section{Some lemmas}

In this section, we collect and prove some lemmas that will be used later. For notions and results related to the Nevanlinna theory, we refer to \cite{goldbergmero}. The key lemma to prove our theorem is Lemma \ref{mainlem}.

\smallskip

Let $f$ be transcendental and entire. The proximity function of $f$ is given by
\[
 m(r,f)=\frac{1}{2\pi}\int_0^{2\pi}\log^+|f(re^{i\theta})|\dd\theta.
\]
Let $n(r,f)$ denote the number of zeros of $f$ in $\overline{D}(0,r)$.  Then the Nevanlinna counting function of zeros of $f$ is
\[N(r,f)=\int_{0}^{r}\frac{n(t,f)-n(0,f)}{t}dt+n(0,f)\log r.\]
The Nevanlinna characteristic of $f$ is defined as
\[T(r,f):=m(r,f)+N(r,f).\]
The maximal modulus of $f$ is $M(r,f)=\max_{|z|=r}|f(z)|$.

It is a classical result that, for $0<r<R$, we have
\begin{equation}\label{characteristic}
 T(r,f)\leq\log^+M(r,f)\leq\frac{R+r}{R-r}\,T(R,f).
\end{equation}

The \emph{order} of an entire function $f$ is defined as
\[
 \rho(f)=\limsup_{r\to\infty}\frac{\log\log M(r,f)}{\log r}
 =\limsup_{r\to\infty}\frac{\log T(r,f)}{\log r}.
\]
The function $f$ is said to be of \emph{finite order} if $\rho(f)<\infty$.

\medskip

The following is a simple observation for functions of finite order.

\begin{lemma}\label{lema1}
Let $f$ be a non-constant entire function of finite order $\rho(f)$.
Let $\kappa>1$ and $K>\kappa^{\rho(f)}$ be fixed. Then there exist
arbitrarily large $r$ such that
\[
 T(\kappa r,f)\leq K T(r,f).
\]
\end{lemma}

\begin{proof}
We prove by contradiction. Otherwise, there exists $r_0$ such that $T(\kappa r,f)>KT(r,f)$ for all $r>r_0$. Since $\kappa>1$, we have $T(\kappa^n r,f)>K^nT(r,f)$ for all $n\in\mathbb N$. Note that $f$ has finite order. So,
\[
 \begin{aligned}
 \rho(f)&\geq\limsup_{n\to\infty}
       \frac{\log T(\kappa^n r,f)}{\log(\kappa^n r)}\\
 &\geq\lim_{n\to\infty}\frac{n\log K+\log T(r,f)}{n\log\kappa+\log r}\\
 &=\frac{\log K}{\log\kappa}>\rho(f).
 \end{aligned}
\]
This is a contradiction.
\end{proof}

Note that the conclusion of Lemma~\ref{lema1} need not hold for all sufficiently large $r$. In the following we shall fix $\kappa=4$. 

\begin{comment}
In fact, for the function in Example~\ref{irregular} we have, by
\eqref{characteristic} and \eqref{jump},
\[
 \frac{T(4t_k,f)}{T(t_k,f)}
 \geq\frac{\log M(2t_k,f)}{3\log M(t_k,f)}\to\infty.
\]
\end{comment}

We use $\meas (\cdot)$ and $\area (\cdot)$ for the one and two dimensional Lebesgue measures, respectively.

\begin{lemma}\label{pmea}
Let $f$ be a non-constant entire function of finite order and fix
$0<c_1<c_2$. For $K$ sufficiently large and all sufficiently large
$r$, the set
\begin{equation}\label{fr}
 F_r:=\left\{s\in[c_1T(r,f),c_2T(r,f)]:T(4e^s,f)\leq K T(e^s,f)\right\}
\end{equation}
satisfies 
$$\meas F_r\geq \frac{c_2-c_1}{2}T(r,f).$$
\end{lemma}

\begin{proof}
Put $h(s)=\log T(e^s,f)$ and fix $\sigma>\rho(f)$. Then $h$ is increasing in $s$ and $h(s)\leq\sigma s$ for large $s$. Put $I_r=[c_1T(r,f),c_2T(r,f)]$ and $\eta_0=\log 4$. We have
\[
 \begin{aligned}
 \int_{I_r}\log\frac{T(4e^s,f)}{T(e^s,f)}\dd s
 &=\int_{c_1T(r,f)}^{c_2T(r,f)}\big(h(s+\eta_0)-h(s)\big)\dd s\\
 &=\int_{c_2T(r,f)}^{c_2T(r,f)+\eta_0}h(s)\dd s
   -\int_{c_1T(r,f)}^{c_1T(r,f)+\eta_0}h(s)\dd s\\
 &\leq \sigma\eta_0(c_2T(r,f)+\eta_0)\\
 &\leq C T(r,f)
 \end{aligned}
\]
for all sufficiently large $r$, where $C $ is independent of $K$. Since the integrand is non-negative and $\geq\log K$ on $I_r\setminus F_r$, we have
\[
 \meas F_r\geq\left(c_2-c_1-\frac{C}{\log K}\right)T(r,f).
\]
The lemma follows by taking $K$ large such that $\log K\geq 2C/(c_2-c_1)$.
\end{proof}

We shall need the following classical result on estimating the logarithmic derivative of a meromorphic function \cite{goldbergmero}.

\begin{lemma}\label{goldberg}
Let $f$ be an entire function with $f(0)=1$ and let $(z_j)$ be
the zeros of $f$, counting multiplicity. Then, for
$|z|<r$ and $f(z)\neq 0$,
\[
 \left|\frac{f'(z)}{f(z)}\right|
 \leq\frac{4r}{(r-|z|)^2}T(r,f)
       +\sum_{|z_j|\leq r}\frac{2}{|z-z_j|}.
\]
\end{lemma}

To estimate the sum appearing in Lemma~\ref{goldberg}, we shall use the a result of Macintyre and Fuchs \cite{MF}. The following form can be found in in \cite[Lemma~2.2\,(i)]{bergweiler26}. We denote by
$D(a,r)$ and $\Dbar(a,r)$ the open and closed disks of radius $r$
about $a$, respectively.

\begin{lemma}\label{fuchs}
Let $z_1,\dots,z_n\in \C$ and $H>0$. There exist $\ell\in\{1,2,\dots,n\}$, $u_1,u_2,\dots, u_{\ell}\in\C$ and $s_1,s_2,\dots, s_{\ell}>0$ satisfying
\[\sum_{k=1}^{\ell}s_{k}^2\leq 4H^2\]
such that
\[\sum_{k=1}^{n}\frac{1}{|z-z_k|}\leq\frac{2n}{H}\quad\text{for }\, z\not\in \bigcup_{k=1}^{\ell}D(u_k,s_k).\]
\end{lemma}

\bigskip

Put, for $0<r<R$,
\[
 A(r,R)=\{z:r<|z|<R\},\qquad A_0(r)=A\left(\frac{4r}{3},\frac{5r}{3}\right)
\]
and
\[
 q(r)=\frac{r}{T(r,f)}.
\]
We now fix $0<c_1<c_2<1$ and take $D_0>4^{\rho(f)}$ so large
that Lemma~\ref{pmea} holds with $K=D_0$. In the following, $F_r$ as defined in \eqref{fr}
will be chosen with this choice of $K$.

\begin{lemma}\label{mainlem}
Let $f$ be as in Theorem~\ref{maintheorem}. There exist constants $c,C>0$ with the following property. For each $A\geq 1$ there exists $\eta>0$ such that, if $r$ is sufficiently large and
\begin{equation}\label{5.1}
 T(4r,f)\leq D_0T(r,f),
\end{equation}
then there are at least $\eta T(r,f)^2$ pairwise disjoint disks $D(b_j,4Aq(r))\subset A(r,2r)$ with $b_j\in A_0(r)$ such that $f$ has no zeros in $D(b_j, 4Aq(r))$ and
\begin{equation}\label{5.2}
 \left|\frac{f'(b_j)}{f(b_j)}\right|\geq\frac{c}{q(r)},\qquad \left|\frac{f'(z)}{f(z)}\right|\leq\frac{C}{q(r)} \quad\text{for }z\in D(b_j,4Aq(r)).
\end{equation}
Moreover, $y_j=\log|f(b_j)|$ belongs to $F_r$. In particular,
\begin{equation}\label{5.3}
 c_1T(r,f)\leq y_j\leq c_2T(r,f),\qquad
 T(4e^{y_j},f)\leq D_0T(e^{y_j},f).
\end{equation}
\end{lemma}

\begin{proof}
Without loss of generality, we assume that $f(0)=1$. Let $z_1,z_2,\dots,z_n$ be the zeros
of $f$ in $\overline{D}(3r,0)$. By the first fundamental theorem of Nevanlinna and \eqref{5.1} we obtain
\begin{equation}\label{zeros}
\left(\log\frac{4}{3}\right)n(3r,0)\leq N(4r,0)\leq T(4r,f)\leq D_0 T(r,f).
\end{equation}
In other words,
$$n=n(3r,0)\leq\frac{D_0}{\log 4/3}T(r,f).$$

Lemma~\ref{goldberg}, applied with $R=3r$, we see that, for $z\in A(r,2r)$,
\begin{equation}\label{5.7}
 \begin{aligned}
 \left|\frac{f'(z)}{f(z)} \right|&\leq \frac{12r}{(3r-|z|)^2}T(3r,f)+\sum_{j=k}^{n}\frac{2}{|z-z_k|}\\
 &\leq\frac{12 D_0}{q(r)}+\sum_{k=1}^n\frac{2}{|z-z_k|}.
 \end{aligned}
\end{equation}

Let $t\geq 24D_0/q(r)$. If $n\geq 1$, we apply Lemma~\ref{fuchs} with $H=8n/t$. Outside the exceptional disks in this lemma, the sum in \eqref{5.7} is at most $4n/H=t/2$. It follows that
\begin{equation}\label{5.8}
 \area\left\{z\in A(r,2r):\left|\frac{f'(z)}{f(z)} \right|>t\right\}
 \leq 4\pi H^2\leq C_4\frac{T(r,f)^2}{t^2},
\end{equation}
where $C_4=256\pi C_2^2$. %If $n=0$, the set on the left hand side is empty and the last bound holds trivially.

Recall that $f$ is bounded on a curve $\gamma$ tending to infinity. Put
\[
 K_0:=\log^+\sup_{z\in\gamma}|f(z)|\]
 and
\[ E_r:=\left\{z\in A_0(r): \log|f(z)|\in F_r\right\}.\]
For $4r/3<s<5r/3$, the circle $|z|=s$ meets $\gamma$ at a point
where $\log|f(z)|\leq K_0<c_1T(r,f)$, provided $r$ is sufficiently large.
On the other hand,
\[
 \log M(s,f)\geq T(s,f)\geq T(r,f)>c_2T(r,f).
\]
Thus there is a circular arc on $\{|z|=s\}$ on which $\log|f(z)|$ takes every value between $c_1T(r,f)$ and $c_2T(r,f)$. Let $z_1$ and $z_2$ be the endpoint of this circular arc so that $\log|f(z_1)|=c_1 T(r,f)$ and $\log|f(z_2)|=c_2 T(r,f)$. Therefore,
\[
 \begin{aligned}
 s\int_{\{\theta:\,se^{i\theta}\in E_r\}} \left|\frac{f'(se^{i\theta})}{f(se^{i\theta})} \right|\dd\theta
 &=\int_{z_1}^{z_2}\left|\frac{f'(z)}{f(z)} \right| |dz|\\
& \geq \re\left( \int_{z_1}^{z_2}\frac{f'(z)}{f(z)}dz\right)\\
 &=\log|f(z_2)|-\log|f(z_1)|\\
 &=\meas F_r.
 \end{aligned}
\]
The last inequality follows since each value in $F_r$ is taken
at least once on the arc.
Integrating with respect to $s$ and using Lemma~\ref{pmea} give
\begin{equation}\label{5.12}
 \int_{E_r}\left|\frac{f'(z)}{f(z)} \right| |dz|^2\geq\frac r3\meas F_r
 \geq\delta rT(r,f),
\end{equation}
where $\delta=(c_2-c_1)/6$.

Note that $\area A_0(r)=\pi r^2$. We have, for $c>0$,
\[
 \int_{E_r\cap\{|f'(z)/f(z)|<c/q(r)\}}\left|\frac{f'(z)}{f(z)} \right| |dz|^2 \leq \pi c rT(r,f).
\]
For $L\geq 2C_3$, put $v=L/q(r)$. By Fubini's theorem and \eqref{5.8},
\begin{equation}\label{5.13}
 \begin{aligned}
 \int_{E_r\cap\{|f'(z)/f(z)|>v\}}\left|\frac{f'(z)}{f(z)} \right| |dz|^2
 &=v\area(E_r\cap\{|f'(z)/f(z)|>v\})\\
&       +\int_v^\infty\area(E_r\cap\{|f'(z)/f(z)|>t\})\dd t\\
 &\leq \frac{2C_4T(r,f)^2}{v}=\frac{2C_4}{L}rT(r,f).
 \end{aligned}
\end{equation}
Choose $c$ small and $L$ large so that $\pi c+2C_4/L\leq\delta/2$.
Put
\[
 M_r:=\left\{z\in E_r:\, \frac{c}{q(r)}\leq \left|\frac{f'(z)}{f(z)} \right| \leq \frac{L}{q(r)}\right\}.
\]
Combining \eqref{5.12} and \eqref{5.13} with the estimate for $|f'(z)/f(z)|<c/q(r)$, we get
\[ \frac{L}{q(r)}\area M_r\geq\int_{M_r}\left|\frac{f'(z)}{f(z)} \right| |dz|^2\geq\frac{\delta}{2}rT(r,f)\]
and hence
\[ \area M_r\geq\beta r^2\quad\text{with}\quad \beta=\frac{\delta}{2L}.\]

We now apply Lemma~\ref{fuchs} again, with $H=\varepsilon r$, where $\varepsilon>0$ is a number to be determined later. We obtain $\ell\, (\leq n)$ disks $D(u_k,s_k)$ satisfying
\[
 \sum_{k=1}^\ell s_k^2\leq 4\varepsilon^2 r^2
\]
such that, by \eqref{zeros} and \eqref{5.7},
\[ \left|\frac{f'(z)}{f(z)} \right|\leq\frac{C_3}{q(r)}+\frac{4n}{\varepsilon r} \leq\frac{C}{q(r)},\qquad C=C_3+\frac{4C_2}{\varepsilon} \]
for $z\in A(r,2r)\setminus \cup_{k=1}^{\ell} D(u_k,s_k)$. Note that $\cup_{k=1}^{\ell} D(u_k,s_k)$ covers all the $z_j$.

Let $A\geq 1$ be fixed and put
\[
 B_r=M_r\setminus\bigcup_{k=1}^\ell D\left(u_k,s_k+5Aq(r)\right).
\]
It then follows from \eqref{zeros} that
\[
 \begin{aligned}
 \area B_r&\geq \area M_r-\pi\sum_{k}^{\ell} (s_k+5q(r))^2\\
 &\geq \beta r^2-2\pi\sum_{k=1}^\ell (s_k^2+25A^2q(r)^2)\\
 &\geq\left(\beta-8\pi\varepsilon^2
                    -\frac{50\pi C_2A^2}{T(r,f)}\right)r^2.
 \end{aligned}
\]
Now we choose $\varepsilon$ so small that $8\pi\varepsilon^2\leq\beta/4$ and then $r$ so large that 
$$\area B_r\geq\beta r^2/2.$$
Note that $c$ and $C$ are independent of $A$.

Since $f$ is transcendental, we have
$$\frac{4Aq(r)}{r}=\frac{4A}{T(r,f)} \to 0$$
as $r\to\infty$. We see that, for $b\in B_r$, the disk $D(b,4Aq(r))$ is contained in $A(r,2r)$ and does not intersect with $D(u_k,s_k)$. It follows that $f$ has no zeros in $D(b,4Aq(r))$ and \eqref{5.2} holds with $b_j=b$. Moreover, \eqref{5.3} follows from $B_r\subset E_r$.

\smallskip

Let $m(r)$ be the maximal number of pairwise disjoint disks of radius $4Aq(r)$ with centers in $B_r$. Then $B_r$ is contained in a union of $m(r)$ disks of radius $8Aq(r)$. This means that
\[
 \frac{\beta}{2}r^2\leq\area B_r\leq64\pi A^2q(r)^2m(r),
\]
which gives the conclusion with $\eta=\beta/(128\pi A^2)$.
\end{proof}

We also need the following well known Ahlfors three islands theorem; see, for instance, \cite[Lemma~2.4]{bergweiler26}.

\begin{lemma}\label{ahlfors}
Let $D_1,D_2,D_3$ be Jordan domains with pairwise disjoint closures. Then there exists $\mu>0$ such that if $h: \mathbb{D}\to\mathbb{C}$ is a holomorphic function satisfying
\[ \frac{|h'(0)|}{1+|h(0)|^2}\geq\mu,\]
then $\mathbb D$ has a subdomain which is mapped bijectively onto one of the $D_j$ by $h$.
\end{lemma}

\bigskip

For $y\in\R$, put
\[
 \begin{aligned}
 Q(y)&=\{w\in\C:|\re w-y|<1,\ |\im w|<2\pi\},\\
 P(y)&=\{w\in\C:|\re w-y|<\log 2,\ |\im w|<3\pi/2\}.
 \end{aligned}
\]
Then $\overline{P(y)}\subset Q(y)$. We will apply Lemma~\ref{ahlfors} to the three rectangles
\[
 D_\nu=\{w\in\C:|\re w|<1,\ |\im w-12\pi\nu|<4\pi\} \qquad\text{for}\quad \nu=1,2,3.
\]
With $\mu$ as in this lemma and $c$ as in Lemma~\ref{mainlem},
we now fix $A\geq 1$ so large that 
\begin{equation}\label{choiceA}
Ac\geq\mu.
\end{equation}
For simplicity, we put
\[
 p(r):=Aq(r)=\frac{Ar}{T(r,f)}.
\]

The following lemma will be used later on and the first part is proved in \cite[Lemma~3.3]{bergweiler26}.

\begin{lemma}\label{2mainlem}
Let $D(b,4p(r))$ be one of the disks given by Lemma~\ref{mainlem} and put $y=\log|f(b)|$. Then there exist a domain $U_b\subset D(b,p(r))$ and a branch $\phi_b$ of the logarithm of $f$ such that
\[ \phi_b:U_b\to Q(y)\]
is bijective. Moreover, with $g_b=\phi_b^{-1}$ and $K_b=g_b(\overline{P(y)})$, we have
\begin{equation}\label{inverse}
 \lambda p(r)\leq |g_b'(w)|\leq\Lambda p(r) \qquad\text{for}\quad w\in\overline{P(y)}
\end{equation}
and
\begin{equation}\label{5.6}
 \area K_b\geq 6\pi(\log 2)\lambda^2p(r)^2,
\end{equation}
where $\lambda,\Lambda>0$ are independent of $r$ and $b$.
\end{lemma}

\begin{proof}
Choose a branch $\phi_0$ of the logarithm of $f$ in $D(b,4p(r))$ with $|\im\phi_0(b)|\leq\pi$ and put
\[
 h(\zeta)=\phi_0(b+p(r)\zeta)-\phi_0(b),\qquad |\zeta|<1.
\]
Then $h(0)=0$ and moreover, by \eqref{5.2} and \eqref{choiceA} we have
\[
 |h'(0)|=p(r)\left|\frac{f'(b)}{f(b)}\right|\geq p(r)\frac{c}{q(r)}= Ac\geq\mu.
\]
By Lemma~\ref{ahlfors}, for some $\nu\in\{1,2,3\}$ the function $\phi_b=\phi_0-12\pi i\nu$ maps a subdomain of $D(b,p(r))$ bijectively onto $\phi_0(b)+D_\nu-12\pi i\nu$. Since $\re\phi_0(b)=y$ and $|\im\phi_0(b)|\leq\pi$, the latter rectangle contains $Q(y)$. Let $U_b$ be the preimage of $Q(y)$.

Since $\phi_b'=f'/f$, \eqref{5.2} then gives
\[
 |g_b'(w)|=\frac{1}{|\phi_b'(g_b(w))|} \geq\frac{q(r)}{C}=\frac{p(r)}{AC} \quad\text{for}\quad w\in Q(y).
\]
On the other hand, put
$\tau=\dist(\overline{P(0)},\partial Q(0))>0$.
Since $|g_b(w)-b|\leq p(r)$ in $Q(y)$, Cauchy's estimate gives
$|g_b'(w)|\leq p(r)/\tau$ on $\overline{P(y)}$.
This proves \eqref{inverse} with $\lambda=1/(AC)$ and
$\Lambda=1/\tau$. Finally,
\[
 \area K_b\geq\int_{P(y)}|g_b'(w)|^2|dw|^2
 \geq\lambda^2p(r)^2\area P(y)=6\pi(\log 2)\lambda^2p(r)^2.
\]
This gives the desired \eqref{5.6}.
\end{proof}

For each sufficiently large $r$ satisfying \eqref{5.1}, fix a collection of disks as in Lemma~\ref{mainlem} and denote by $\mathcal C(r)$ the set of their centers. For each $b\in\mathcal C(r)$ choose $U_b$, $\phi_b$, $g_b$ and $K_b$ as in Lemma~\ref{2mainlem}. Since the sets $K_b$ are pairwise disjoint, we have
\begin{equation}\label{areaK}
 \area\bigcup_{b\in\mathcal C(r)}K_b
 \geq 6\pi(\log 2)\lambda^2p(r)^2\,\eta T(r,f)^2=\alpha r^2,
\end{equation}
where $\alpha>0$ is a constant independent of $r$.

\section{Proof of the theorem}

In this section we prove our theorem. For $A,B\subset\C$, the density of $A$ in $B$ is
\[
 \dens(A,B)=\frac{\area(A\cap B)}{\area B}.
\]

The following result of McMullen \cite{mcmullen11} is useful in giving a lower bound for the Hausdorff dimension.

\smallskip

Let $\mathcal{E}_k$ be a collection of disjoint compact subsets of $\mathbb{R}^n$ satisfying the following two conditions:
\begin{itemize}
\item[(i)] every element of $\mathcal{E}_{k+1}$ is contained in a unique element of $\mathcal{E}_k$;

\item[(ii)] every element of $\mathcal{E}_k$ contains at least one element of $\mathcal{E}_{k+1}$.
\end{itemize}

Let $E_k$ be the union of all elements of $\mathcal{E}_k$ and put $E = \bigcap_{k=1}^\infty E_k$. Suppose that $(\Delta_k)$ and $(d_k)$ are sequences of positive real numbers such that if $F \in \mathcal{E}_k$, then

\[\text{dens}(E_{k+1}, F) \geq \Delta_k\]

and

\[\text{diam} \, F \leq d_k.\]

McMullen's result can be stated as follows.

\begin{lemma}[McMullen]\label{mcm}
Let $E, \mathcal{E}_l, \Delta_l$ and $d_l$ be as above. Then
\[\limsup_{l \to \infty} \frac{\sum_{j=0}^l |\log \Delta_j|}{|\log d_l|} \geq n - \dim E.\]
\end{lemma}

\begin{comment}
\begin{lemma}\label{mcm}
For $n\geq 0$, let $\E_n$ be a non-empty finite collection of
pairwise disjoint compact subsets of $\C$ of positive area such that
\begin{itemize}
\item[\rm (i)] every element of $\E_{n+1}$ is contained in a unique
element of $\E_n$,
\item[\rm (ii)] every element of $\E_n$ contains at least one element
of $\E_{n+1}$.
\end{itemize}
Put $E_n=\bigcup_{F\in\E_n}F$ and $E=\bigcap_{n=0}^{\infty}E_n$.
Suppose that for $F\in\E_n$ we have
\[
 \dens(E_{n+1},F)\geq\Delta_n,\qquad \diam F\leq d_n,
\]
where $0<\Delta_n\leq 1$ and $d_n\to 0$. Then
\[
 \dimH E\geq 2-\limsup_{n\to\infty}\frac{\sum_{j=0}^n|\log\Delta_j|}{|\log d_n|}.
\]
\end{lemma}
\end{comment}

\begin{proof}[Proof of Theorem~\ref{maintheorem}]

With Lemma \ref{mainlem} in hand, it is not difficult to construct a collection of nested sets to which Lemma \ref{mcm} applies. This is similar to the proof in \cite{bergweiler26}.

We first describe how to pass from one annulus to the next. Since $f$ is transcendental, we always have (cf. \cite[Chapter 1, Theorem 6.4]{goldbergmero})
\[
 \lim_{r\to\infty}\frac{T(r,f)}{\log r}=\infty.
\]
We may thus assume that $r$ is sufficiently large so that
\begin{equation}\label{growth}
 e^{c_1T(r,f)}\geq 4r\quad\text{and}\quad T(r,f)\geq\log r.
\end{equation}
By Lemma \ref{lema1}, let $r$ be large enough and satisfy \eqref{5.1} and let $b\in\mathcal C(r)$. Put
$R=|f(b)|$ and $y=\log R$. By \eqref{5.3} and \eqref{growth},
\[
 R\geq e^{c_1T(r,f)}\geq4r\quad\text{and}\quad T(4R,f)\leq D_0T(R,f).
\]
Hence Lemma~\ref{mainlem} and Lemma~\ref{2mainlem} apply with $r$ replaced by $R$. Note also that
\begin{equation}\label{circle}
 f(K_b)=\exp\big(\overline{P(y)}\big)
       =\{z:R/2\leq |z|\leq 2R\}.
\end{equation}

For each $a\in\mathcal C(R)$, choose a branch $\ell_a$ of the
logarithm in $D(a,4p(R))$ such that $|\im\ell_a(a)|\leq\pi$.
Since $D(a,4p(R))\subset A(R,2R)$, we have
\[
 0<\re\ell_a(z)-y<\log 2 \quad\text{for}\quad z\in D(a,4p(R)).
\]
Moreover, $4p(R)<|a|$, so $\re(z/a)>0$ in this disk. Thus
$|\im(\ell_a(z)-\ell_a(a))|<\pi/2$ and consequently
$\ell_a(D(a,4p(R)))\subset P(y)$. It follows that
\[
 \psi_{b,a}=g_b\circ\ell_a:D(a,4p(R))\to g_b(P(y))\subset K_b
\]
is a univalent branch of $f^{-1}$. By \eqref{inverse}, for $z\in D(a,4p(R))$,
\begin{equation}\label{step}
 \frac{\lambda p(r)}{2R}\leq
 |\psi_{b,a}'(z)|=\frac{|g_b'(\ell_a(z))|}{|z|}
 \leq\frac{\Lambda p(r)}{R}.
\end{equation}

Put
\[
 X_b:=\bigcup_{a\in\mathcal C(R)}\psi_{b,a}(K_a).
\]
The sets in the above union are pairwise disjoint. By \eqref{step} and \eqref{areaK},
\[
 \begin{aligned}
 \area X_b=\sum_{a\in\mathcal C(R)}\int_{K_a}|\psi_{b,a}'(z)|^2 |dz|^2&\geq\frac{\lambda^2p(r)^2}{4R^2}\sum_{a\in\mathcal C(R)}\area K_a\\
 &\geq\frac{\alpha\lambda^2}{4}p(r)^2.
 \end{aligned}
\]
Since $K_b\subset D(b,p(r))$, we obtain
\begin{equation}\label{density}
 \dens(X_b,K_b)\geq\frac{\alpha\lambda^2}{4\pi}.
\end{equation}

We now construct the collections $\E_n$. By Lemma~\ref{lema1}, there exists $r_0>1$ sufficiently large satisfying \eqref{5.1}. Fix $b_0\in\mathcal C(r_0)$ and put $\E_0=\{K_{b_0}\}$. With $b_j\in\mathcal C(r_j)$ being chosen, we put
\[
 r_{j+1}=|f(b_j)| \quad\text{and choose}\quad b_{j+1}\in\mathcal C(r_{j+1}).
\]
For each sequence $\boldsymbol b=(b_0,\ldots,b_n)$ thus obtained, define
\[
 \Psi_{\boldsymbol b}
   :=\psi_{b_0,b_1}\circ\cdots\circ\psi_{b_{n-1},b_n}\quad\text{and}\quad
 F_{\boldsymbol b}:=\Psi_{\boldsymbol b}(K_{b_n}).
\]
Let $\E_n$ consist of all these sets $F_{\boldsymbol b}$.
By construction, $\Psi_{\boldsymbol b}$ is univalent in $D(b_n,4p(r_n))$. In fact, for $0\leq j<n$, the branch $\psi_{b_j,b_{j+1}}$ maps
$D(b_{j+1},4p(r_{j+1}))$ into $K_{b_j}\subset D(b_j,p(r_j))$.

The elements of $\E_{n+1}$ obtained by adjoining one more center
to $\boldsymbol b$ are precisely the sets
\[
 \Psi_{\boldsymbol b}\big(\psi_{b_n,a}(K_a)\big), \quad\text{where}\quad a\in\mathcal C(r_{n+1}).
\]
They are pairwise disjoint compact subsets of $F_{\boldsymbol b}$. Thus the collections $\E_n$ satisfy (i) and (ii) before the statement of Lemma~\ref{mcm}. With $E_n$ and $E$ as there, we have
\[
 E_{n+1}\cap F_{\boldsymbol b}=\Psi_{\boldsymbol b}(X_{b_n}).
\]
By the Koebe distortion theorem, there exists an absolute constant
$D\geq 1$ such that
\[
 \frac{|\Psi_{\boldsymbol b}'(z)|}{|\Psi_{\boldsymbol b}'(w)|}
 \leq D\quad\text{for}\quad z,w\in D(b_n,p(r_n)).
\]
Thus \eqref{density} yields
\begin{equation}\label{uniform}
 \begin{aligned}
 \dens(E_{n+1},F_{\boldsymbol b})
 &=\frac{\displaystyle\int_{X_{b_n}}|\Psi_{\boldsymbol b}'|^2|dz|^2}
        {\displaystyle\int_{K_{b_n}}|\Psi_{\boldsymbol b}'|^2|dz|^2}\\
 &\geq\frac{1}{D^2}\dens(X_{b_n},K_{b_n})
 \geq\frac{\alpha\lambda^2}{4\pi D^2}=:\Delta>0.
 \end{aligned}
\end{equation}

It remains to estimate the diameters. By \eqref{step}, we have
\[
 \begin{aligned}
 \diam F_{\boldsymbol b}
 &\leq 2p(r_n)\prod_{j=1}^n\frac{\Lambda p(r_{j-1})}{r_j}
 =2p(r_0)\prod_{j=1}^n\frac{\Lambda p(r_j)}{r_j}\\
 &=2p(r_0)\prod_{j=1}^n\frac{A\Lambda}{T(r_j,f)}.
 \end{aligned}
\]
By \eqref{growth} we have $r_j\geq 4^jr_0$ and $T(r_j,f)\geq\log r_j\geq j\log 4$. We may therefore take
\[
 d_n=\frac{2p(r_0)}{n!}\left(\frac{A\Lambda}{\log 4}\right)^n.
\]
So $d_n\to 0$ and by Stirling's formula, $|\log d_n|=n\log n+O(n)$. Lemma~\ref{mcm}, together with \eqref{uniform}, gives
\[
 \dimH E\geq 2-\limsup_{n\to\infty}\frac{(n+1)|\log\Delta|}{|\log d_n|}=2.
\]

\medskip

We show that $E\subset I(f)\cap J(f)$. Let $z\in E$ and denote by $F_n$ the element of $\E_n$ containing $z$. With the above notation we have
\[
 f^n(F_n)=K_{b_n}\subset A(r_n,2r_n).
\]
Since $r_n\geq4^nr_0$, we have $z\in I(f)$. To show $z\in J(f)$, recall that $f$ is bounded on the curve $\gamma$ tending to infinity. It follows from \eqref{circle} that $f^{n+1}(F_n)$ contains the circle $|w|=r_{n+1}$, which must intersect with $\gamma$. Hence there exists $z_n\in F_n$ such that $f^{n+1}(z_n)\in\gamma$ and thus
\[
 |f^{n+2}(z_n)|\leq\sup_{w\in\gamma}|f(w)|<\infty.
\]
But $|z_n-z|\leq d_n\to 0$, while $f^{n+2}(z)\to\infty$.
Therefore, the iterates of $f$ are not equicontinuous at $z$ (with respect to the spherical metric). This means that $z\in J(f)$. So,
\[
 2=\dimH E\leq\dimH(I(f)\cap J(f))\leq\dimH I(f)\leq 2.
\]
This completes the proof of the theorem.
\end{proof}

%\bibliography{dynamics}

\bigskip

\noindent
Weiwei Cui\\
Research Center for Mathematics and Interdisciplinary Sciences\\
Shandong University\\
Qingdao, 266237\\
China\\
{\tt Email: weiwei.cui@sdu.edu.cn }

\end{document}